\documentclass[12pt,reqno]{amsart}
  \usepackage[utf8]{inputenc}
  \usepackage[T1]{fontenc}
  \usepackage[usenames, dvipsnames]{color}
  \usepackage{ulem}
  \usepackage{xcolor}
  
  \usepackage{dsfont, amsfonts, amsmath, amssymb,amscd, stmaryrd, latexsym, amsthm, dsfont}
  \usepackage[frenchb,english]{babel}
  \usepackage{enumerate}
  \usepackage{longtable}
  \usepackage{geometry}
  \usepackage{float}
  \usepackage{tikz}
  \usetikzlibrary{shapes,arrows}
  \usepackage{float}
  \usepackage{tikz}
  \usepackage{xypic}
  \usetikzlibrary{shapes,arrows}
  \usepackage{setspace}
  \usepackage{amsmath}
  
  \usepackage{pifont}
  \usepackage{float}
  \usepackage{tikz}
  \usepackage{xypic}
  \usetikzlibrary{shapes,arrows}

  \newtheorem{theorem}{Theorem}[section]
  \newtheorem{lemma}[theorem]{Lemma}
  \newtheorem{proposition}[theorem]{Proposition}
  \newtheorem{corollary}[theorem]{Corollary}
  
  \theoremstyle{remark}
  \newtheorem{remark}[theorem]{\bf Remark}

  \usepackage[pagebackref]{hyperref}
  \renewcommand*{\backref}[1]{}\renewcommand*{\backrefalt}[4]{\ifcase #1 (\tt not cited)\or (\tt cited on page~#2)\else (\tt cited on pages~#2)\fi}
  
  \usepackage{hyperref}
  \hypersetup{
  	colorlinks=true,
  	urlcolor=blue,
  	citecolor=blue}
  \def\NN{\mathbb{N}}
  \def\RR{\mathds{R}}
  \def\HH{I\!\! H}
  \def\QQ{\mathbb{Q}}
  \def\CC{\mathds{C}}
  \def\ZZ{\mathbb{Z}}
  \def\DD{\mathds{D}}
  \def\OO{\mathcal{O}}
  \def\kk{\mathds{k}}
  \def\KK{\mathbb{K}}
  \def\ho{\mathcal{H}_0^{\frac{h(d)}{2}}}
  \def\LL{\mathbb{L}}
  \def\L{\mathds{k}_2^{(2)}}
  \def\M{\mathds{k}_2^{(1)}}
  \def\k{\mathds{k}^{(*)}}
  \def\l{\mathds{L}}
  
\begin{document}
  	\selectlanguage{english}

  	\def\NN{\mathbb{N}}
  	\def\RR{\mathds{R}}
  	\def\HH{I\!\! H}
  	\def\QQ{\mathbb{Q}}
  	\def\CC{\mathds{C}}
  	\def\ZZ{\mathbb{Z}}
  	\def\DD{\mathds{D}}
  	\def\OO{\mathcal{O}}
  	\def\kk{\mathds{k}}
  	\def\KK{\mathbb{K}}
  	\def\ho{\mathcal{H}_0^{\frac{h(d)}{2}}}
  	\def\LL{\mathbb{L}}
  	\def\L{\mathds{k}_2^{(2)}}
  	\def\M{\mathds{k}_2^{(1)}}
  	\def\k{\mathds{k}^{(*)}}
  	\def\l{\mathds{L}}

  	\def\G{\mathrm{G}}
  	\def\r2{\mathrm{rank}}

  	\title[On the Galois group of the maximal unramified pro-$2$-extension]{ On the Galois group of the maximal unramified pro-$2$-extension over the cyclotomic $\mathbb Z_2$-extension of some real biquadratic fields}

  	\author[M. M. Chems-Eddin]{Mohamed Mahmoud Chems-Eddin}
  	\address{Mohamed Mahmoud CHEMS-EDDIN: Department of Mathematics, Faculty of Sciences Dhar El Mahraz,
  		Sidi Mohamed Ben Abdellah University, Fez,  Morocco }
  	\email{2m.chemseddin@gmail.com}

  	\author[I. Daqaq]{Ikrame Daqaq}
  	\address{Ikrame Daqaq: Department of Mathematics, Faculty of Sciences Dhar El Mahraz,
  		Sidi Mohamed Ben Abdellah University, Fez,  Morocco }
  	\email{ikramedq@gmail.com}



  	\selectlanguage{english}
  	
  	\maketitle

  	\selectlanguage{english}
  	
  	\maketitle

  	\begin{abstract} 
  		For any   natural number $n$, we construct a new family of number fields $k$   of degree $2^{n+2}$ whose $2$-class group is isomorphic to   $\ZZ/2\ZZ\times \ZZ/2\ZZ$ such that the Galois group of the maximal unramified extension of $k$ is isomorphic to      the dihedral group.
  		In fact, we construct  new examples   of families of real biquadratic fields  for which the layers of the cyclotomic $\mathbb Z_2$-extension satisfy the previous   conditions and  whose unramified abelian $2$-Iwasawa modules are isomorphic to $\ZZ/2\ZZ\times \ZZ/2\ZZ$. 
  	\end{abstract}
  	
  	\selectlanguage{english}
  	
  	\maketitle

  	\selectlanguage{english}
  	
  	\maketitle
  	
  	\section{\bf Introduction}
  	Let $k$ be a number field. 
  	A   $\ZZ_\ell$-extension of $k$ is an infinite extension of $k$ denoted by  $k_\infty$ such that $\mathrm{Gal}(k_\infty/k)$  is topologically isomorphic to $\ZZ_\ell$, where $\ZZ_\ell$ is the ring of $\ell$-adic numbers. 
  	It is well known that for each integer $n\geq 1$, the extension $k_\infty/k$ contains a unique field denoted by $k_n$ and called the $n$th layer of the cyclotomic $\ZZ_\ell$-extension of $k$   of degree $\ell^n$. Furthermore, we have:
  	$$k=k_0\subset k_1 \subset k_2 \subset\cdots \subset k_n \subset \cdots  \subset k_\infty=\bigcup_{n\geq 0} k_n.$$
  	In particular, for an odd prime number $\ell$, let $ \QQ_{\ell, n}$   be the unique real subfield  of the cyclotomic field  $\QQ(\zeta_{\ell^{n+1}}) $ of degree $\ell^n$ over $\QQ$,  
  	and for $\ell=2$,   let $  \QQ_{2, n}$ be the field $\QQ(2\cos( {2\pi}/{2^{n+2}}))$, for all $n\geq 1$.
  	Then   $k_n= k\QQ_{\ell, n}$ and $k_\infty= \bigcup k_n$. The field $k_n$ is called the $n$th layer of the cyclotomic $\ZZ_\ell$-extension of $k$.
  	The inverse limit $X(k)=\varprojlim \mathbf{C}l_\ell(k_n)$
  	with respect to the norm maps is called the Iwasawa module for $k_\infty/k$. A central theorem due to Iwasawa, affirms that  there exist integers $\lambda$,  $\mu\geq 0$ and  $\nu$, all independent of $n$, and  an integer $n_0$ such that:
  	\begin{eqnarray}\label{iwasawa}h_\ell(k_n)=\ell^{\lambda n+\mu \ell^n+\nu},\end{eqnarray}
  	for all $n\geq n_0$.  Here $h_\ell(k)$ denotes the $\ell$-class number of a number field $k$. The integers $\lambda$,  $\mu$ and  $\nu$ are called   Iwasawa invariants of $k_\infty/k$ (cf. \cite{iwasawa59}).

  	A well-known conjecture in this direction due to	Greenberg states that the invariants $\mu$ and $\lambda$ must be equal to $0$ for totally real number
  	fields (cf. \cite{Greenberg}). Moreover,  Ferrero and Washington    (cf. \cite{FerreroWashington}) that the $\mu$-invariant always vanishes
  	for the cyclotomic $\mathbb Z_\ell$-extension when the number field is abelian over the field $\mathbb{Q}$ of rational numbers.
  	Various mathematicians have worked towards proving the vanishing of the $\lambda$-invariant for certain number
  	fields for which the fundamental discriminant has small number of prime factors
  	(cf. \cite{d,AziziRezzouguiZekhniniDebrecen,ChemseddinINT,Ajn, 7, 8,2,3,4}).
  	Consider $\G_{k_\infty}=\mathrm{Gal}(\mathcal{L}(k_\infty)/k_\infty)$, the Galois group of the maximal unramified pro-$\ell$-extension $\mathcal{L}(k_\infty)$ of $k_\infty$. By class field theory, the Iwasawa module  $X(k)$ is isomorphic to the maximal abelian quotient group of $\G_{k_\infty}$, which is  
  	$\mathrm{Gal}(L(k_\infty)/k_\infty)$ the Galois group of the maximal unramified abelian pro-$\ell$-extension $L(k_\infty)$ of $k_\infty$. Note that   Greenberg's conjecture means that
  	$  \# X(k)=[L(k_\infty):k_\infty]$ is finite. The investigation of the structure of the group $\G_{k_\infty}$ for a given number field was 
  	of major importance in point of view of  many mathematicians (cf. \cite{AziziRezzouguiZekhniniDebrecen,d,f,a,c,ca}). Notice the these works concerns the case of  quadratic number fields.
  	
  	Very recently, several authors investigated theses problems on real biquadratic number fields (cf. \cite{maxim,chemshamza,Elmahi1,Elmahi2,Elmahi3, jerrari}). 
  	In particular, most of them investigated   the structure of the group $\G_{k_\infty}$, where $k$ is a real biquadratic field of the form $$k=  \QQ(\sqrt{pq_1}, \sqrt{q_1q_2}),$$
  	where $p\equiv 5\pmod 8$ and $q_1\equiv q_2\equiv3\pmod 4$  are three prime numbers such that $\ \left( \frac{p}{q_1} \right)=\ \left( \frac{p}{q_2} \right)$. These fields satisfy Greenberg's conjecture and we have $ X(k)   \simeq \ZZ/2\ZZ\times \ZZ/2\ZZ.$
  	
  	In the this paper, we discover a new family of real biquadratic number fields $K$ defined by 
  	$$K=\QQ(\sqrt{q_1q_2},\sqrt{q_1q_3p})$$
  	where  $q_1\equiv 3 \pmod 4$, $q_2\equiv q_3\equiv 3\pmod 8$   and $p\equiv 5\pmod 8$ be distinct prime numbers such that 
  	$\left( \frac{q_1q_2}{q_3} \right)=-1$ and  $\left( \frac{q_1}{p} \right)=\left( \frac{q_2}{p} \right)=1$. We show that for all $n\geq 0$,  
  	$\mathbf{C}l_2(K_n)\simeq \ZZ/2\ZZ\times \ZZ/2\ZZ$ (this implies that $\lambda=\mu=0$ for $K_\infty/K$)
  	and so  the fields in this family satisfy   Greenberg's conjecture.   Moreover, we give a necessary and sufficient condition  for $ \G_{K_\infty}$ to be abelian, and construct a subfamily for which we have  
  	$ \G_{K_\infty}$ is isomorphic to  the dihedral group. In fact, the main result of this paper is the following:
  	\begin{theorem}[\bf The Main Theorem]\label{maintheorem}    
  		Let  $q_1\equiv  q_2\equiv q_3\equiv 3\pmod 8$   and $p\equiv 5\pmod 8$ be distinct prime numbers such that 
  		$\left( \frac{q_1q_2}{q_3} \right)=\left(\frac{q_3}{p}\right)=-1$ and  $\left( \frac{q_1}{p} \right)=\left( \frac{q_2}{p} \right)=1$. 
  		Put  $ K:=\QQ(\sqrt{q_1q_2},\sqrt{q_1q_3p})$.     
  		Then, for all $n\geq 0$, we have:
  		$$	\mathbf{C}l_2(K_n) \simeq \ZZ/2\ZZ\times \ZZ/2\ZZ.$$
  		Therefore, 	$X(K)   \simeq \ZZ/2\ZZ\times \ZZ/2\ZZ.$ 
  		Moreover, letting $C(F):=\QQ(\sqrt{2q_1q_2},\sqrt{pq_1q_3}, \sqrt{2p})$, we have:
  		\begin{enumerate}[$1)$]
  			\item The group  $ \mathrm{Gal}(\mathcal{L}(K_n)/K_n)$ is abelian if and only if 
  			$h_2(pq_1q_2)=h_2(C(F))=4$. Moreover, we have:
  			\item If  $h_2(pq_1q_2)=4$ and $h_2(C(F))$ is divisible by $8$, then $ \mathrm{Gal}(\mathcal{L}(K)/K)$ is abelian and 
  			for all $n\geq 1$, $ \mathrm{Gal}(\mathcal{L}(K_n)/K_n)$ is isomorphic to the dihedral group. 
  			\item If  $h_2(pq_1q_2)$ is divisible by $8$, then for all $n\geq 0$,   $ \mathrm{Gal}(\mathcal{L}(K_n)/K_n)$ is isomorphic to the  dihedral group. In particular, 
  			if $h_2(pq_1q_2)=h_2(C(F))=8$,  then for all $n\geq 0$,   $ \mathrm{Gal}(\mathcal{L}(K_n)/K_n)$ is   isomorphic to  $D_8$,   the dihedral group of order $8$.
  		\end{enumerate}
  		Here $h_2(d)$    denotes the $2$-class number of the real quadratic field $\mathbb{Q}(  \sqrt{d} )$.
  	\end{theorem}


  	\section{\bf Preliminaries from Class Field Theory}\label{sec2}

  	Let us start by recalling some facts from class field theory that will be very useful for our proofs.  Let $k$ be  a number field and  $\mathbf{C}l_2(k)$ be its $2$-class group. Let  $k^{(1)}$  be the Hilbert $2$-class field of $k$, that is  the maximal unramified  abelian  extension
  	of $k$ whose degree over $k$ is a $2$-power. Put $k^{(0)} = k$ and let $k^{(i)}$ denote the Hilbert $2$-class field of $k^{(i-1)}$
  	for any integer $i\geq 1$. Then the sequence of fields
  	$$k=k^{(0)} \subset k^{(1)} \subset  k^{(2)}  \subset \cdots\subset k^{(i)} \cdots \subset  \bigcup_{i\geq 0} k^{(i)}=\mathcal{L}(k)$$
  	is called   the $2$-class field tower of $k$. If for all $i\geq1$,  $k^{(i)}\neq k^{(i-1)}$, the tower is said to be infinite, otherwise the tower is said to be  finite, and the minimal integer $i$ satisfying the condition $k^{(i)}= k^{(i-1)}$ is called the length of the tower. The field $\mathcal{L}(k)$ is called the maximal unramified pro-$2$-extension  of $k$ and for $k_\infty $ the cyclotomic $\ZZ_2$-extension of $k$, the group $\G_{k_\infty}=\mathrm{Gal}(\mathcal{L}(k_\infty)/k_\infty)$ is isomorphic to the inverse limit $\varprojlim \mathrm{Gal}(\mathcal{L}(k_n)/k_n)$ with respect to the restriction map.
  	
  	One of the most important and difficult problems in algebraic number theory is to decide whether or not a $2$-class field tower of a number field  is finite. Furthermore, the study of the structure of the Galois group of the tower is an open problem. Assume that $\mathbf{C}l_2(k)$ is isomorphic to  $\ZZ/2\ZZ \times \ZZ/2\ZZ$. In this case, the Hilbert $2$-class field tower of $k$ terminates in at most two steps (cf. \cite{Ki76}). In this  case, it is well-known that  $\mathrm{G}_k=\mathrm{Gal}(\mathcal{L}(k)/k)$ is isomorphic to one of the following $2$-groups
  	$V=\ZZ/2\ZZ \times \ZZ/2\ZZ$,  $Q_{2^m}$,   $D_{2^m}$,  and $S_{2^m}$ namely the Klein four group, the quaternion,   dihedral and semidihedral groups respectively,  of order $2^m$,  where $m\geq3$ and  $m\geq4$ for $S_{2^m}$. 
  	Let $x$ and $y$ be such that $\mathrm{G}_k= \langle x,y\rangle$.
  	The  commutator subgroup $\G_k'$ of $\G_k$  is always cyclic and $\G_k'= \langle x^2\rangle$. The group $\G_k$ possesses exactly three subgroups of index $2$ which are:
  	\begin{eqnarray*}
  		H_1 = \langle x^2,  xy\rangle,\quad H_2 = \langle x^2,  y\rangle,\quad H_3 = \langle x\rangle. 
  	\end{eqnarray*}
  	Note also that for the two cases $Q_8$ and $V$, each $H_i$ is cyclic. For the case $D_m$, with $m>3$,  $H_2$ and $H_1$ are also dihedral. For $Q_{2^m}$, with $m>3$,  $H_2$ and $H_1$ are quaternion. Finally for $S_{2^m}$,
  	$H_2$ is dihedral whereas $H_1$ is quaternion. Furthermore,  if $\G_k$ is isomorphic to $V$ (resp.  $Q_{8}$),  then the subgroups $H_i$ are cyclic of order $2$ (resp. $4$).\label{grps props}
  	If $\G_k$ is isomorphic to $ Q_{2^m}$, with $m>3$,  $ D_{2^m}$, with $m>3$ or $ S_m$,  then   $H_3$ is cyclic and $H_i/H_i'$ is of type $(2, 2)$ for $i\in \{1,  2\}$,  where $H_i'$ is the commutator subgroup of $H_i$.

  	Let  $A(k)$, $B(k)$ and $C(k)$ be the subfields of $k^{(2)}$ fixed by $H_1$,  $H_2$ and $H_3$ receptively.
  	If $k^{(2)}\not=k^{(1)}$,  $\langle x^4\rangle$ is the unique subgroup of $\G_k'$ of index $2$.
  	Let  $L$ ($L$ is defined only if $k^{(2)}\not=k^{(1)}$)  be
  	the subfield of $k^{(2)}$ fixed by $\langle x^4\rangle$. Then $A(k)$, $B(k)$ and $C(k)$ are the three quadratic subextensions of $k^{(1)}/k$ and $L$ is the unique subfield of $k^{(2)}$ such that $L/k$ is a nonabelian Galois extension of degree $8$. For more details we refer the reader to \cite{acz, Ki76}.

  	Let us recall the     definition of Taussky's conditions $A$ and $B$.
  	Let $k'$ be a cyclic unramified extension of a number field  $k$ and $j_{k'/k}$ denotes the basic homomorphism:
  	$$j_{k'/k}:\mathbf{C}l({k})\longrightarrow \mathbf{C}l({k'}), $$
  	induced by extension of ideals from $k$ to $k'$. Thus,  we say
  	\begin{enumerate}[\rm $\bullet$]
  		\item $k'/k$ satisfies condition $A$ if and only if  $|\ker(j_{k'/k})\cap N_{k'/k}(\mathbf{C}l(k'))|>1$.
  		\item $k'/k$ satisfies condition $B$ if and only if  $|\ker(j_{k'/k})\cap N_{k'/k}(\mathbf{C}l(k'))|=1$.
  	\end{enumerate}
  	\noindent In \cite[Theorem 2]{Ki76} Kisilevsky characterized the structure of $G_k$. We summarize   results of  \cite[Theorem 2]{Ki76} in the following table $($Table \ref{tablecapi}$)$.
  	\newpage
  	\begin{table}[H]
  		$${ \begin{tabular}{|cc|cc|cc|c|}
  				\hline
  				$|\ker  (j_{A(k)/k})|$ & $(A/B)$ & $|\ker  (j_{B(k)/k})|$&$(A/B)$ & $|\ker  (j_{C(k)/k})|$&$(A/B)$& \;\;\;$G_k$\;\;\;\\
  				\hline
  				$4$&A & $4$ & $A$ & $4$&$A$ & $(2, 2)$\\
  				
  				$2$& $A$ & $2$&$A$ & $2$ &$A$ & $Q_3$\\
  				
  				$4$&$A$  & $2$&$B$ & $2$&$B$ & $D_{2^m},  m\geq3$\\
  				
  				$2$ &$A$ & $2$&$B$ & $2$&$B$ &  $Q_{2^m},  m>3$\\
  				
  				$2$ &$B$ & $2$&$B$ & $2$&$B$ &  $S_{2^m},  m>3$\\
  				\hline
  		\end{tabular}}$$
  		\caption{Capitulation types}\label{tablecapi}
  	\end{table}

  	We  draw the following useful remarks.

  	\begin{remark}\label{rmk 1 preliminaries} 
  		The $2$-class group of  $C(k)$ is cyclic.
  	\end{remark}
  	\begin{remark}\label{rem2}  	 
  		The $2$-class groups of the three unramified quadratic  extensions of $k$ are cyclic if and only if  $k^{(1)}=k^{(2)}$ or  $k^{(1)}\not=k^{(2)}$ and $\G_k\simeq Q_{8}$. In the other cases the $2$-class group of only one unramified quadratic  extension is cyclic and the others are of type $(2,  2)$.
  	\end{remark}
  	
  	So the situation of the Hilbert $2$-class field tower  of $k$ and its three quadratic unramified extensions can be  schematized according to the two cases:
  	
  	\begin{enumerate}[$\bullet $]
  		\item  If  $h_2(C(k))= 2$, we have:
  		\begin{figure}[H]	$$
  			\begin{tikzpicture} [scale=1.2]
  				\node (k)  at (0,  0) {$k$};
  				\node (K)  at (-1,  1) {$A(k)$};
  				\node (F)  at (1,  1) {$B(k)$};
  				\node (L)  at (0,  1) {$C(k)$};
  				\node (L*)  at (0,  2) {$A(k)^{(1)}=B(k)^{(1)}=  C(k)^{(1)}=k^{(1)}=k^{(2)}$};
  				\draw (k) --(K)  node[scale=0.4,  midway,  below right]{};
  				\draw (k) --(F)  node[scale=0.4,  midway,  below right]{};
  				\draw (k) --(L)  node[scale=0.4,  midway,  below right]{\Large \bf2};
  				\draw (k) --(L)  node[scale=0.4,  midway,  below right]{};
  				\draw (L) --(L*)  node[scale=0.4,  midway,  below right]{\Large \bf2};
  				\draw (K) --(L*)  node[scale=0.4,  midway,  below right]{};
  				\draw (F) --(L*)  node[scale=0.4,  midway,  below right]{};
  			\end{tikzpicture}    		 $$
  			\caption{The case $h_2(C(k))= 2$}\label{fig1}\end{figure}
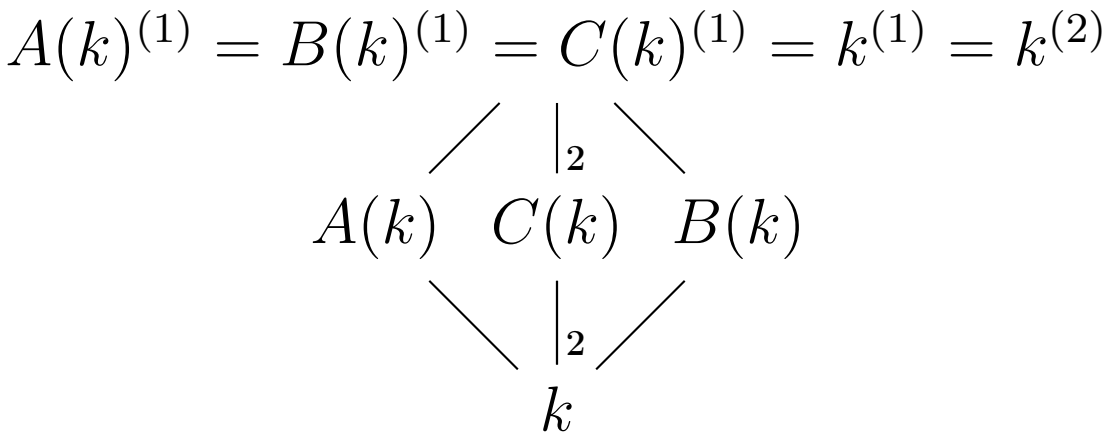
  		\item If $h_2(C(k))\geq 4$, we have:
  		\begin{figure}[H] $$	\begin{tikzpicture} [scale=1.2]
  				\node (k)  at (0,  0) {$k$};
  				\node (K)  at (-1,  1) {$A(k)$};
  				\node (F)  at (1,  1) {$B(k)$};
  				\node (L)  at (0,  1) {$C(k)$};
  				\node (L*)  at (0,  2) {$k^{(1)}$};
  				\node (Lpq1)  at (0,  3) {$A(k)^{(1)}=B(k)^{(1)}$};
  				\node (Lpq1*1)  at (0,  4.75) {$A(k)^{(2)}=B(k)^{(2)}=C(k)^{(1)}=k^{(2)}$};
  				\draw (k) --(K)  node[scale=0.4,  midway,  below right]{};
  				\draw (k) --(F)  node[scale=0.4,  midway,  below right]{};
  				\draw (k) --(L)  node[scale=0.4,  midway,  below right]{\Large \bf2};
  				\draw (k) --(L)  node[scale=0.4,  midway,  below right]{};
  				\draw (L) --(L*)  node[scale=0.4,  midway,  below right]{\Large \bf2};
  				\draw (K) --(L*)  node[scale=0.4,  midway,  below right]{};
  				\draw (F) --(L*)  node[scale=0.4,  midway,  below right]{};
  				\draw (L*) --(Lpq1)  node[scale=0.4,  midway,  below right]{\Large \bf \hspace{-0.2cm}\;\;\;2};
  				\draw (Lpq1) --(Lpq1*1)  node[scale=0.4,  midway,  below right]{\Large \bf$\frac{ h_2( C(k) )}{4}$};
  			\end{tikzpicture} $$	
  			\caption{The case  $h_2(C(k))\geq 4$}\label{fig2}\end{figure}
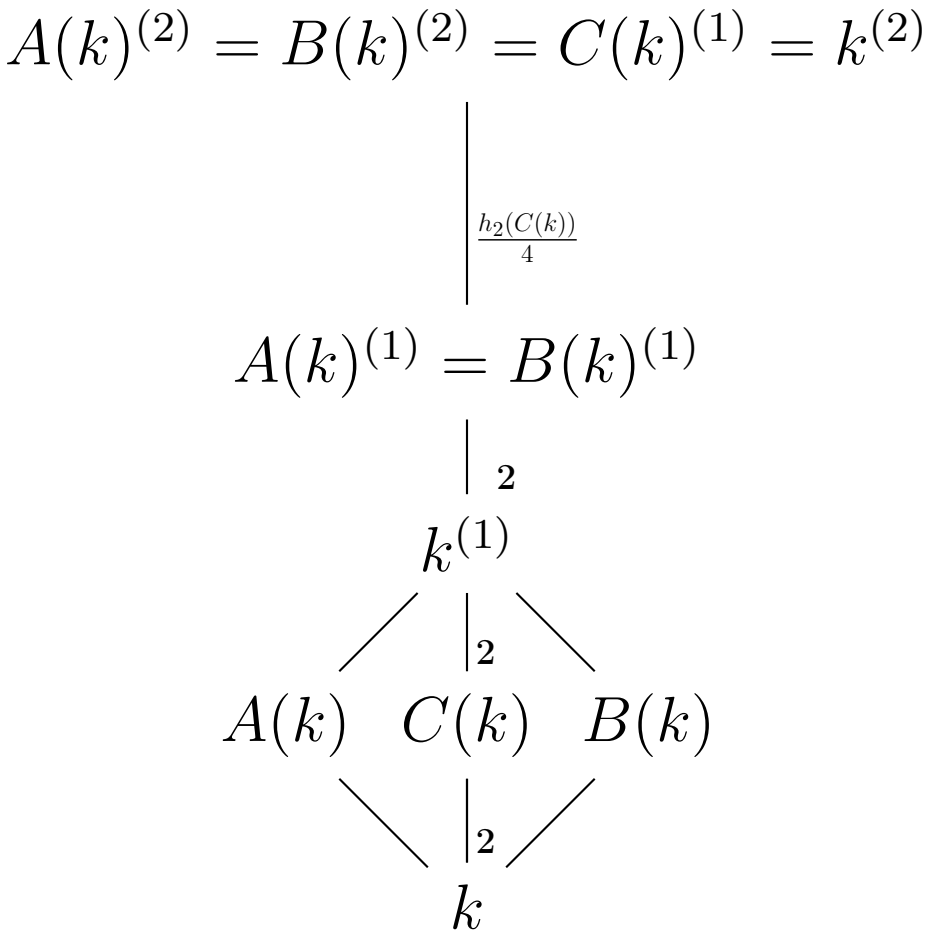
  	\end{enumerate}


  	\noindent\textbf{Notations:}  Keep the above assumptions and notations. The $n$th  layer  of the cyclotomic $\mathbb{Z}_2$-extension of the fields $A(k)$, $B(k)$ and $C(k)$ will be denoted $A_n(k)$, $B_n(k)$ and $C_n(k)$ respectively.

  	\bigskip
  	
  	We cite the following  useful lemma which  is a particular case of a result of Chems-Eddin, Derhem, Sodaigui and   Talbi (cf.  \cite[Theorem 2.23]{CDST}).
  	
  	\begin{lemma}[\cite{CDST}, Theorem 2.23] \label{ineqcapker}
  		Let $L/K$ be an   unramified extension of real number fields and $ M$ a real number field that is linearly independent with $K$. Assume that $L/K$ is cyclic.  Then,  the number of ideals classes of $K$ that capitulate in $L$ is less than or equal to number of ideals classes of $KM$ that capitulate in $LM$, that is:
  		$$|\ker(j_{L/K})|\leq  |\ker(j_{LM/KM})|.$$
  	\end{lemma}

  	\bigskip
  	Let us now recall some other   useful lemmas. The following result is called the ambiguous class number formula.
  	
  	\begin{lemma}[\cite{Qinred}, Lemma 2.4]\label{AmbiguousClassNumberFormula} Let $k/k'$ be a quadratic extension of number fields. If the class number of $k'$ is odd, then the  rank of the  $2$-class group of $k$ is given by
  		$$\r2({\mathbf{C}l_2(k)})=t-1-e,$$
  		with  $t$ is the number of  ramified primes (finite or infinite) in the extension  $k/k'$ and $e$ is  defined by   $2^{e}=[E_{k'}:E_{k'} \cap N_{k/k'}(k^*)]$.
  	\end{lemma}

  	The following lemma is a particular case of Fukuda's Theorem  \cite{fukuda}.

  	\begin{lemma}[\cite{fukuda}]\label{lm fukuda}
  		Let $k_\infty/k$ be a $\mathbb{Z}_2$-extension and $n_0$  an integer such that any prime of $k_\infty$ which is ramified in $k_\infty/k$ is totally ramified in $k_\infty/k_{n_0}$.
  		\begin{enumerate}[\rm $1)$]
  			\item If there exists an integer $n\geq n_0$ such that   $h_2(k_n)=h_2(k_{n+1})$, then $h_2(k_n)=h_2(k_{m})$ for all $m\geq n$.
  			\item If there exists an integer $n\geq n_0$ such that $\r2( \mathbf{C}l_2(k_n))= \r2(\mathbf{C}l_2(k_{n+1}))$, then
  			$\r2(\mathbf{C}l_2(k_{m}))= \r2(\mathbf{C}l_2(k_{n}))$ for all $m\geq n$.
  		\end{enumerate}
  	\end{lemma}

  	\section{\bf Preliminaries on Fundamental Unit of Some Real Quadratic Fields and Applications}\label{sec3}
  	In this section we collect and prove some   results on fundamental units of real quadratic fields that will be useful later. 
  	
  	\begin{lemma}[\cite{Az-00}, Lemme 5]\label{A}
  		Let $d >1$ be a square free integer and $\epsilon_d=x+y\sqrt{d}$ where x, y are integers or semi-integers. If $N(\epsilon_d)=1$, then $2(x+1)$, $2(x-1)$, $2d(x+1)$ and $2d(x-1)$ are not square in $\QQ$.
  	\end{lemma}
  	
  	\begin{lemma}[\cite{AzAekhTouCor}, Lemme 2]   \label{B}
  		Let $d \equiv 1 \pmod 4$ be a positive square free integer and $\epsilon_d=x+y\sqrt{d}$ be the fundamental unit of $\QQ(\sqrt{d})$. Assume that $N(\epsilon_d)=1$, then
  		\begin{enumerate}[$1)$]
  			\item  $x+1$ and $x-1$ are not squares in $\QQ$, i.e $2\epsilon_d$ is not a square in $\QQ(\sqrt{d})$.
  			\item  For all primes $p$ dividing $d$, $p(x+1)$ and $p(x-1)$ are not squares in $\QQ$.
  		\end{enumerate}
  	\end{lemma}
  	
  	\begin{lemma} \label{chemsed}
  		Let $d \equiv 1 \pmod 4$ be a positive square free integer and $\epsilon_d=x+y\sqrt{d}$ the fundamental unit of $\QQ(\sqrt{d})$. Assume that $N(\epsilon_d)=1$.
  		\begin{enumerate}[$1)$]
  			\item If $d \equiv 1 \pmod 8$, then both $x$ and $y$ are even.
  			
  			\item If $d \equiv 5 \pmod 8$, then $x$ and $y$ can be either even or odd. 
  			Moreover, if $x$ and $y$ are odd, then 
  			$x+2$ and $x-2$ are not squares in $\NN$.
  		\end{enumerate}
  	\end{lemma}
  	

  	\begin{lemma}[\cite{BenSnyder25PartII,AzchemsTrends,CAZbol}]\label{varepq1q2_2q1q2}
  		Let $p,q$ be distinct primes $\equiv 3\bmod 4$. Then
  		\begin{enumerate}[$1)$]
  			\item $\sqrt{\epsilon_{pq}}=\frac12(a\sqrt{p}+b\sqrt{q})$,\; for some  $a,b\in\ZZ$ with $a\equiv b\pmod 2$;
  			
  			moreover, $\frac1{4}(a^2p-b^2q)=(p/q)=-(q/p)$ $($cf. \cite[Lemma 6]{BenSnyder25PartII}$)$.
  			\item   Let 	$q_1\equiv q_2\equiv3 \pmod 8$ be two distinct prime numbers. Then   $\sqrt{\epsilon_{2q_1q_2}} = \frac{\sqrt{2}}{2}(x+y\sqrt{{2q_1q_2}})  $ where $x$ and $y$  are two integers such that $2=-x^2+2q_1q_2y^2$ (cf. \cite[Lemma 4]{AzchemsTrends}).   
  			
  			\item   Let
  			$q_1\equiv7 \pmod 8$ and $q_2\equiv3 \pmod 8$ be two prime numbers. Then     $\sqrt{\epsilon_{2q_1q_2}} = \frac{\sqrt{2}}{2}(a\sqrt{2q_1}+b\sqrt{q_2})  $  where $a$ and $b$   are two integers such that $(-1)^{\gamma}2=2q_1a^2-b^2q_2$ (cf. \cite[Lemmas 5 and 7]{CAZbol}).
  			Here  $\gamma=0$ or $1$ according to whether $\left(\frac{q_2}{q_1}\right)=-1$ or not.
  			
  		\end{enumerate}
  	\end{lemma}

  	\begin{lemma}\label{lm1}	 
  		Let  $q_1 \equiv q_3\equiv 3\pmod 8$ and  $p\equiv 5\pmod 8$ be distinct prime numbers such that   $\left( \frac{q_1}{p} \right)=1$. Put $\epsilon_{pq_1q_3}=x+y \sqrt{q_1q_3p}$ with $x$ and $y$ are two integers or two semi-integers.
  		Then out of the following numbers 
  		$$2p(x+1) , \quad 2q_1\left(x+\left(\frac{q_1}{q_3}\right)\right)    \quad \text{ or }   \quad  2q_3\left(x-\left(\frac{q_1}{q_3}\right)\right)$$ 
  		exactly one of them is a square in $\NN$. Moreover, if $\left(\frac{p}{q_3}\right)=-1$, then 
  		$2q_1\left(x+\left(\frac{q_1}{q_3}\right)\right)$ is a square in $\NN$.
  		More precisely, we have:  
  		\begin{enumerate}[$1)$]
  			\item If $\left(\frac{p}{q_3}\right)=1$ and  $2p(x+1)$ is a square in $\NN$, then 
  			$$\sqrt{\epsilon_{pq_1q_3}}=y_1\sqrt{p}+y_2\sqrt{q_1q_3} \quad \text{ and }\quad py_1^2-q_1q_3y_2^2=1.$$
  			\item If  $2q_1\left(x+\left(\frac{q_1}{q_3}\right)\right)$ is a square in $\NN$, then  
  			$$ \sqrt{\epsilon_{pq_1q_3}}=y_1\sqrt{q_1}+y_2\sqrt{pq_3} \quad \text{ and }\quad   q_1y_1^2-pq_3y_2^2=\left(\frac{q_1}{q_3}\right).$$
  			\item If $\left(\frac{p}{q_3}\right)=1$ and  $2q_3\left(x-\left(\frac{q_1}{q_3}\right)\right)$ is a square in $\NN$, then 
  			$$  \sqrt{\epsilon_{pq_1q_3}}=y_1\sqrt{q_3}+y_2\sqrt{pq_1} \quad \text{ and } \quad  -q_3y_1^2+pq_1y_2^2 =\left(\frac{q_1}{q_3}\right).$$
  		\end{enumerate}
  		Here $y_1$ and $y_2$ are two integers or two semi-integers.
  	\end{lemma}
  	\begin{proof}Notice that $N(\epsilon_{pq_1q_3})=1$ and  $pq_1q_3\equiv 5\pmod 8$. By Lemma \ref{chemsed}, $\epsilon_{q_1q_3p}=\frac{1}{2}(a+b \sqrt{q_1q_3p})$, where $a$ and $b$ are two even integers or two odd integers. Using \ref{A} and \ref{B}, we have the following possible systems:
  		
  		\ding{229} Assume that $a$ and $b$ are even,  i.e.,  $a=2x$ and $b=2y$ for some integers $x$ and $y$. So the fact that
  		$N(\epsilon_{pq_1q_3})=1$ gives $x^2-1=(x-1)(x+1)=pq_1q_3y$. Therefore, by the unique factorization in $\mathbb{Z}$ and Lemmas \ref{A} and \ref{B}, we have:
  		\begin{align*}
  			(1)
  			\left\{
  			\begin{array}{l}
  				x \pm 1 = 2py_1^2 \\
  				x \mp 1 = 2q_1q_3y_2^2,
  			\end{array}
  			\right.  & \quad
  			(2)
  			\left\{
  			\begin{array}{l}
  				x \pm 1 = 2q_1y_1^2 \\
  				x \mp 1 = 2pq_3y_2^2,
  			\end{array}
  			\right. & \quad
  			\text{ or } \quad(3)
  			\left\{
  			\begin{array}{l}
  				x \pm 1 = 2q_3 y_1^2 \\
  				x \mp 1 = 2pq_1y_2^2.
  			\end{array}
  			\right. 
  		\end{align*}
  		Here $y_1$ and $y_2$ are two integers such that $y=2y_1y_2$.	Using the properties of Legendre symbols, we shall eliminate systems that do not occur.

  		\begin{enumerate}[$\bullet$]
  			\item   Notice that   the  following system 
  			$\left\{
  			\begin{array}{l}
  				x - 1 = 2py_1^2 \\
  				x + 1 = 2q_1q_3y_2^2 
  				
  			\end{array}
  			\right.$  eliminated, since otherwise we get
  			$-1=\left( \frac{2py_1^2}{q_1} \right)=\left( \frac{x-1}{q_1} \right)=\left( \frac{x+1-2}{q_1} \right)=\left( \frac{-2}{q_1} \right)=1$, which is impossible.
  			
  			For the case of the system $\left\{
  			\begin{array}{l}
  				x + 1 = 2py_1^2 \\
  				x - 1 = 2q_1q_3y_2^2 
  			\end{array}
  			\right.$, we get the following equalities:
  			$$\left(\frac{q_3}{p}\right)=\left( \frac{2q_1q_3y_2^2}{p} \right)=\left( \frac{x-1}{p} \right)=\left( \frac{x+1-2}{p} \right)=\left( \frac{-2}{p} \right)=1,$$   
  			$$-1=-\left(\frac{p}{q_1}\right)=\left( \frac{2py_1^2}{q_1} \right)=\left( \frac{x+1}{q_1} \right)=\left( \frac{x-1+2}{q_1} \right)=\left( \frac{2}{q_1} \right)=-1,$$  
  			and 
  			$$-\left(\frac{p}{q_3}\right)=\left( \frac{2py_1^2}{q_3} \right)=\left( \frac{x+1}{q_3} \right)=\left( \frac{x-1+2}{q_3} \right)=\left( \frac{2}{q_3} \right)=-1.$$ 
  			
  			Therefore, if we are in the case of $(1)$, then $\left(\frac{q_3}{p}\right)=1$ and  $\left\{
  			\begin{array}{l}
  				x + 1 = 2py_1^2 \\
  				x - 1 = 2q_1q_3y_2^2 .
  			\end{array}
  			\right.$
  			It follows, by adding   (resp. subtracting) the equations of this system we get:
  			$$\sqrt{\epsilon_{pq_1q_3}}=y_1\sqrt{p}+y_2\sqrt{q_1q_3} \quad \text{ and }\quad py_1^2-q_1q_3y_2^2=1.$$

  			\item Similarly the system 
  			$\left\{
  			\begin{array}{l}
  				x - 1 = 2q_1y_1^2 \\
  				x + 1 = 2pq_3y_2^2 
  				
  			\end{array}
  			\right.$ (resp. $\left\{
  			\begin{array}{l}
  				x + 1 = 2q_1y_1^2 \\
  				x - 1 = 2pq_3y_2^2 
  			\end{array}
  			\right.$) implies that we have  
  			$\left(\frac{q_1}{q_3}\right)=  -1$ (resp. $ \left(\frac{q_1}{q_3}\right) =1$). 	
  			
  			Therefore, if we are in the case of system $(2)$, 	then 
  			$$\left\{
  			\begin{array}{l}
  				x + \left(\frac{q_1}{q_3}\right) = 2q_1y_1^2 \\
  				x - \left(\frac{q_1}{q_3}\right) = 2pq_3y_2^2.
  			\end{array}
  			\right.$$
  			
  			It follows, by adding   (resp. subtracting) the equations of this system we get:
  			$$ \sqrt{\epsilon_{pq_1q_3}}=y_1\sqrt{q_1}+y_2\sqrt{pq_3} \quad \text{ and }\quad   q_1y_1^2-pq_3y_2^2=\left(\frac{q_1}{q_3}\right).$$

  			\item  Now consider the cases of systems $(3)$. Notice that, as above,  in the case of 
  			$\left\{
  			\begin{array}{l}
  				x - 1 = 2q_3y_1^2 \\
  				x + 1 = 2pq_1y_2^2 
  				
  			\end{array}
  			\right.$, we get:
  			$\left(\frac{q_3}{p}\right)= 1$ and  
  			$\left(\frac{q_1}{q_3}\right)= 1$.

  			Moreover, in the case of
  			$\left\{
  			\begin{array}{l}
  				x + 1 = 2q_3y_1^2 \\
  				x - 1 = 2pq_1y_2^2 
  				
  			\end{array}
  			\right.$, we get
  			$\left(\frac{q_3}{p}\right)= 1$ and 
  			$\left(\frac{q_1}{q_3}\right)= -1$.

  			Therefore, if we are in the case of system $(3)$, 	then 	
  			$$\left(\frac{q_3}{p}\right)= 1\quad \text{ and } \quad
  			\left\{
  			\begin{array}{l}
  				x - \left(\frac{q_1}{q_3}\right) = 2q_3y_1^2 \\
  				x + \left(\frac{q_1}{q_3}\right) = 2pq_1y_2^2 
  			\end{array}
  			\right.$$
  			It follows, by adding   (resp. subtracting) the equations of this system we get: 	
  			$$  \sqrt{\epsilon_{pq_1q_3}}=y_1\sqrt{q_3}+y_2\sqrt{pq_1} \quad \text{ and } \quad  -q_3y_1^2+pq_1y_2^2=\left(\frac{q_1}{q_3}\right).$$

  		\end{enumerate}

  		\ding{229} Now assume that $a$ and $b$ are odd. Put $a=x$ and $b=y$.   So the fact that
  		$N(\epsilon_{pq_1q_3})=1$ gives $a^2-4=(a-2)(a+2)=pq_1q_3b$. Therefore, by the unique factorization in $\mathbb{Z}$ and Lemmas \ref{A} and \ref{B}, we have:
  		\begin{align*}
  			(1)
  			\left\{
  			\begin{array}{l}
  				a \pm 2 = pb_1^2 \\
  				a \mp 2 = q_1q_3b_2^2,
  			\end{array}
  			\right.  & \quad
  			(2)
  			\left\{
  			\begin{array}{l}
  				a \pm 2 = q_1b_1^2 \\
  				a \mp 2 = pq_3b_2^2,
  			\end{array}
  			\right. & \quad
  			(3)
  			\left\{
  			\begin{array}{l}
  				a \pm 2 = q_3 b_1^2 \\
  				a \mp 2 = q_1b_2^2,
  			\end{array}
  			\right. (b=b_1b_2)
  		\end{align*}
  		Here $b_1$ and $b_2$ are two integers such that $b=  b_1b_2$.

  		\begin{enumerate}[$\bullet$]
  			\item Assume that   $(1)$ holds.  Notice that if 
  			$\left\{
  			\begin{array}{l}
  				a - 2 = pb_1^2 \\
  				a + 2 = q_1q_3b_2^2 
  			\end{array}
  			\right.$, then we have:
  			$1=\left( \frac{pb_1^2}{q_1} \right)=\left( \frac{a-2}{q_1} \right)=\left( \frac{a+2-4}{q_1} \right)=\left( \frac{-4}{q_1} \right)=-1$, which is impossible. So this sub-case is eliminated.
  			So   we have $\left\{
  			\begin{array}{l}
  				a + 2 = pb_1^2 \\
  				a - 2 = q_1q_3b_2^2 
  			\end{array}
  			\right.$. Notice moreover that we have:
  			
  			$$\left(\frac{q_3}{p}\right)=\left( \frac{q_1q_3b_2^2}{p} \right)=\left( \frac{a -2}{p} \right)=\left( \frac{a+2-4}{p} \right)=\left( \frac{-4}{p} \right)=1,$$   
  			
  			$$1=\left(\frac{p}{q_1}\right)=\left( \frac{pb_1^2}{q_1} \right)=\left( \frac{a+2}{q_1} \right)=\left( \frac{a-2+4}{q_1} \right)=\left( \frac{4}{q_1} \right)=1$$ 
  			and
  			$$\left(\frac{p}{q_3}\right)=\left( \frac{pb_1^2}{q_3} \right)=\left( \frac{a+2}{q_3} \right)=\left( \frac{a-2+4}{q_3} \right)=\left( \frac{4}{q_3} \right)=1.$$ 
  			Therefore, we have $\left(\frac{q_3}{p}\right)=1$ and  by adding   (resp. subtracting) the equations of this system we get:	 	$$ \sqrt{\epsilon_{pq_1q_3}}=(b_1/2)\sqrt{p}+(b_2/2)\sqrt{q_1q_3} \quad \text{ and }\quad p(b_1/2)^2-q_1q_3(b_2/2)^2=1.$$

  			\item 	We proceed similarly for the remaining cases.	
  			
  		\end{enumerate}	
  		Plugging all the above investigations together, we get the statement of our lemma.	
  	\end{proof}

  	\begin{lemma}{\label{lm12}} 	Let  $q_1 \equiv 7\pmod 8$, $  q_3\equiv 3\pmod 8$ and  $p\equiv 5\pmod 8$ be distinct prime numbers such that   $\left( \frac{q_1}{p} \right)=1$. Put $\epsilon_{pq_1q_3}=x+y \sqrt{q_1q_3p}$ with $x$ and $y$ are two integers.
  		\begin{enumerate}[$1)$]
  			\item Assume that  $\left(\frac{p}{q_3}\right)=1$.
  			Then out of the following numbers 
  			$$ 2p(x+1) , \quad   2q(x+1)  \quad \text{ or }   \quad 2r(x-1)  $$ 
  			exactly one of them is a square in $\NN$. Moreover, we have:
  			\begin{enumerate}[$a)$]
  				\item If $2p(x+1)$ is a square in $\NN$, then 
  				$$\sqrt{\epsilon_{pq_1q_3}}=y_1\sqrt{p}+y_2\sqrt{q_1q_3} \quad \text{ and }\quad 1=py_1^2-q_1q_3y_2^2.$$

  				\item If $2q(x+1)$ is a square in $\NN$, then 
  				$$\sqrt{\epsilon_{pq_1q_3}}=y_1\sqrt{q_1}+y_2\sqrt{pq_3} \quad \text{ and }\quad 1=q_1y_1^2-pq_3y_2^2.$$

  				\item If $2r(x-1)$ is a square in $\NN$, then 
  				$$\sqrt{\epsilon_{pq_1q_3}}=y_1\sqrt{q_3}+y_2\sqrt{pq_1} \quad \text{ and }\quad 1=pq_1y_2^2-q_3y_1^2.$$

  			\end{enumerate}
  			
  			\item Assume that  $\left(\frac{p}{q_3}\right)=-1$. Then $2q_1(x+\left(\frac{q_1}{q_3}\right))$ is a square in $\NN$. Moreover, we have: 	$$\sqrt{\epsilon_{pq_1q_3}}=y_1\sqrt{q_1}+y_2 \sqrt{pq_3}\quad \text{ and }\quad
  			q_1y_1^2-pq_3y_2^2=\left(\frac{q_1}{q_3}\right).$$
  		\end{enumerate}
  		Here $y_1$ and $y_2$ are two integers.
  	\end{lemma}
  	\begin{proof}
  		The proof of this lemma uses the same procedure as in that of Lemma \ref{lm1}.
  	\end{proof}

  	\begin{lemma}\label{lmlm}
  		Let $q_2 \equiv q_3\equiv 3\pmod 8$ and  $p\equiv 5\pmod 8$ be distinct prime numbers such that $\left( \frac{q_2}{p} \right)=1$.
  		Put $\epsilon_{2pq_2q_3}=a+b\sqrt{2q_1q_2}$, where $a$ and $b$ are two integers. We have:
  		\begin{enumerate}[$\bullet$]
  			\item  If $\left( \frac{q_3}{p} \right)=-1$, then $q_3(a-1)$ is a square in $\NN$. Moreover, we have:
  			$$\sqrt{\epsilon_{2pq_2q_3}}=b_1\sqrt{2q_3}+b_2\sqrt{pq_2} \quad \text{ and }\quad pq_2b_2^2-2q_3b_1^2=1.$$
  			
  			\item If $\left( \frac{q_3}{p} \right)=1$, then $p(a-1)$ is a square in $\NN$. Moreover, we have:
  			$$\sqrt{\epsilon_{2pq_2q_3}}=b_1\sqrt{q_2q_3}+b_2\sqrt{2p} \quad \text{ and }\quad  q_2q_3b_1^2-2pb_2^2=1.$$
  		\end{enumerate}
  		Here $b_1$ and $b_2$ are two integers.
  	\end{lemma}
  	\begin{proof}
  		The proof of this lemma uses the same procedure as in that of Lemma \ref{lm1}.
  	\end{proof}
  	
  	\medskip
  	Let  $q_1\equiv 3 \pmod 4$, $q_2\equiv q_3\equiv 3\pmod 8$   and $p\equiv 5\pmod 8$ be distinct prime numbers such that 
  	$\left( \frac{q_1q_2}{q_3} \right)=-1$ and  $\left( \frac{q_1}{p} \right)=\left( \frac{q_2}{p} \right)=1$.
  	Let 
  	$K=\QQ(\sqrt{q_1q_2},\sqrt{q_1q_3p})$. According to \cite[Theorem 1.4-$28)$]{ChemseddinINT}, we have 
  	\begin{eqnarray}\label{eqAx}
  		\r2(\mathbf{C}l_2(K)) = \r2(X(K)) =2.
  	\end{eqnarray}
  	This fact, motivates the following result. 
  	\medskip
  	
  	\begin{theorem}\label{iso}
  		Let  $q_1\equiv 3 \pmod 4$, $q_2\equiv q_3\equiv 3\pmod 8$   and $p\equiv 5\pmod 8$ be distinct prime numbers such that 
  		$\left( \frac{q_1q_2}{q_3} \right)=-1$ and  $\left( \frac{q_1}{p} \right)=\left( \frac{q_2}{p} \right)=1$. 
  		\begin{enumerate}[$1)$]
  			\item Let $K=\QQ(\sqrt{q_1q_2},\sqrt{q_1q_3p})$. Then, 
  			$$	\mathbf{C}l_2(K)\simeq\ZZ/2\ZZ\times\ZZ/2\ZZ  \quad \text{ if and only if } \quad  \left(\frac{q_3}{p}\right)=-1.$$

  			\item 	Let  $F=\QQ(\sqrt{2q_1q_2},\sqrt{q_1q_3p})$. Then,
  			$$	\mathbf{C}l_2(F)\simeq\ZZ/2\ZZ\times\ZZ/2\ZZ  \quad \text{ if and only if } \quad    
  			q_1\equiv 3 \pmod 8 \text{ and }  \left(\frac{q_3}{p}\right)=-1   .$$
  		\end{enumerate}
  		
  	\end{theorem}
  	\begin{proof}
  		\begin{enumerate}[$1)$]
  			\item Let us start by proving the first item. Let  $K=\QQ(\sqrt{q_1q_2},\sqrt{q_1q_3p})$.  As by {\cite[Theorem 2]{ezra}}, we have $h_2(q_1q_2)=1$, 
  			the  class number formula gives:
  			\begin{eqnarray}\label{eqcl}
  				h_2(K)=\frac{1}{4}q(K) h_2(pq_1q_3)h_2(pq_2q_3).
  			\end{eqnarray}
  			Let $i\in\{1,2\}$.	Notice that by \cite[Theorem 5-a)]{ezra}, 
  			$h_2(pq_iq_3)$ is divisible by $2$,    and $h_2(pq_iq_3)=2$ if and only if 
  			$\left( \frac{q_3}{p} \right)=-1$. On the other hand, we have:
  			\begin{enumerate}[$\bullet$]
  				\item Assume that  	$\left( \frac{q_3}{p} \right)=-1$, then by making use of Wada's algorithm and Lemmas \ref{varepq1q2_2q1q2}, {\ref{lm12}} and \ref{lm1}, we check that  
  				$$E_K=\langle-1, \epsilon_{q_1q_2}, \sqrt{\epsilon_{pq_1q_3}\epsilon_{q_1q_2}}, \sqrt{\epsilon_{pq_2q_3}\epsilon_{q_1q_2}}  \rangle 	.$$
  				Hence $q(\KK)=4$.
  				\item  Assume that   	$\left( \frac{q_3}{p} \right)=1$, then from Lemmas \ref{varepq1q2_2q1q2}, {\ref{lm1}} and \ref{lm12}, we deduce that at least one of the units 
  				$\sqrt{\epsilon_{pq_1q_3}\epsilon_{pq_2q_3}}$, 	$\sqrt{\epsilon_{q_1q_2}\epsilon_{pq_2q_3}}$, 
  				$\sqrt{\epsilon_{q_1q_2}\epsilon_{pq_1q_3}}$ or 	$\sqrt{\epsilon_{q_1q_2}\epsilon_{pq_1q_3}\epsilon_{pq_2q_3}}$ is in $K$. 
  				Therefore, $q(K)\geq 2$.
  			\end{enumerate}
  			Therefore, we deduce from \eqref{eqcl} that $h_2(K)=4$ if and only if $\left( \frac{q_3}{p} \right)=-1$. Hence, we have the first item.
  			
  			\item Now let us prove the second item. 	Put  $F=\QQ(\sqrt{2q_1q_2},\sqrt{pq_1q_3})$.  
  			Notice that by \cite[Corollary 19.7]{coner}  $h_2(2q_1q_2)=2$ and by \cite[Proposition 1]{BenjShn(22)} $h_2(2pq_2q_3)=4$. So  by class number formula, we have:
  			\begin{eqnarray}\label{eqcl2}
  				h_2(F)=2q(F)h_2(pq_1q_3). 
  			\end{eqnarray}
  			Notice that by \cite[Theorem 5-a)]{ezra}, 
  			$h_2(pq_1q_3)$ is divisible by $2$,  and $h_2(pq_1q_3)=2$ if and only if 
  			$\left( \frac{q_3}{p} \right)=-1$. Therefore, \eqref{eqcl2} implies that 
  			if  $\left( \frac{q_3}{p} \right)=1$, then $h_2(K)$ is divisible by $8$.
  			
  			So in what follows assume that $\left( \frac{q_3}{p} \right)=-1$. 
  			Thus, the equality \eqref{eqcl2} gives	$h_2(F)=4q(F) $. Moreover, we have:
  			\begin{enumerate}[$\bullet$]
  				\item Assume that $q_1\equiv 3\pmod 8$. Then    Lemmas   \ref{varepq1q2_2q1q2}, {\ref{lm1}} and   \ref{lmlm} we give $\sqrt{\epsilon_{2q_1q_2}}=x_1\sqrt{q_1q_2}+x_2\sqrt{2}$ , $\sqrt{\epsilon_{2pq_2q_3}}=y_1\sqrt{2q_3}+y_2\sqrt{pq_2}$ and $\sqrt{\epsilon_{pq_1q_3}}=z_1\sqrt{q_1}+z_2\sqrt{pq_3}$, where $x_1$, $x_2$, $y_1$, $y_2$, $z_1$ and $z_2$ rational numbers.
  				
  				Therefore, 
  				$\sqrt{\epsilon_{2q_1q_2}}$, $\sqrt{\epsilon_{pq_1q_3}}$, $\sqrt{\epsilon_{2pq_2q_3}} \notin F$ and $\sqrt{\epsilon_{2q_1 q_2}\epsilon_{pq_1q_3}}$, $\sqrt{\epsilon_{2q_1 q_2}\epsilon_{2pq_2q_3}}$, $\sqrt{\epsilon_{pq_1q_3}\epsilon_{2pq_2q_3}}$,
  				$\sqrt{\epsilon_{2q_1q_2}\epsilon_{pq_1q_3}\epsilon_{2pq_2q_3}} \notin F$. Therefore, by Wada's algorithm, we have:
  				$$E_F=\langle-1,  \epsilon_{2q_1q_2}, \epsilon_{pq_1q_3}, \epsilon_{2pq_2q_3} \rangle 	.$$
  				Hence,	$q(F)=1$ and so $h_2(F)=4$.
  				\item   If $q_1\equiv 7\pmod 8$, then by  Lemmas   \ref{varepq1q2_2q1q2} and {\ref{lm12}}, $\sqrt{\epsilon_{2q_1q_2}\epsilon_{pq_1q_3}} \in F$.
  				Therefore,    $q(F)>1$ and so $h_2(F)$ is divisible by $8$.
  			\end{enumerate}
  			It follows that $h_2(F)	=4$ if and only if $ q_1\equiv 3 \pmod 8 \text{ and }  \left(\frac{p}{q_3}\right)=-1$. Notice moreover,
  			that $F/\QQ(\sqrt{2q_2q_3p})$ is ramified, and by genus theory the $2$-rank of the class group of $\QQ(\sqrt{2q_2q_3p})$ is equal to $2$. Therefore, $   \r2(\mathbf{C}l_2(F)) =2$.  So we have the second item.
  		\end{enumerate}
  		This completes the proof.
  	\end{proof}

  	\begin{corollary}
  		Let  $q_1\equiv 3 \pmod 4$, $q_2\equiv q_3\equiv 3\pmod 8$   and $p\equiv 5\pmod 8$ be distinct prime numbers such that 
  		$\left( \frac{q_1q_2}{q_3} \right)=-1$ and  $\left( \frac{q_1}{p} \right)=\left( \frac{q_2}{p} \right)=1$. 
  		Then, $  \mathbf{C}l_2(K )\simeq X(K)\simeq\ZZ/2\ZZ\times\ZZ/2\ZZ$ if and only if 
  		$q_1\equiv 3 \pmod 8 \text{ and }  \left(\frac{q_3}{p}\right)=-1.$ 
  		Otherwise, 
  		for all $n\geq 1$,   $h_2(K_n)$ is divisible by $8$.
  	\end{corollary}
  	\begin{proof}
  		By Theorem \ref{iso}, $  \mathbf{C}l_2(K ) \simeq\ZZ/2\ZZ\times\ZZ/2\ZZ$.  Moreover,  we have
  		$   \r2(\mathbf{C}l_2(F)) =2$ (cf. the proof of Theorem \ref{iso}). 
  		Since $K_1= \QQ(\sqrt{q_1q_2},\sqrt{q_1q_3p},\sqrt{2})$, the extension $K_1/F$ is unramified. Since 
  		$\mathbf{C}l_2(F)\simeq\ZZ/2\ZZ\times\ZZ/2\ZZ$ if and only if   $q_1\equiv 3 \pmod 8$ and $\left(\frac{q_3}{p}\right)=-1    $, 
  		this implies that  $\mathbf{C}l_2(K_1)\simeq\ZZ/2\ZZ\times\ZZ/2\ZZ$ if and only if   $q_1\equiv 3 \pmod 8$ and $\left(\frac{q_3}{p}\right)=-1    $ (cf. Remark \ref{rem2}). Otherwise, $h_2(K_1)$ is divisible by $8$.
  		Therefore, the fact that  for all $n\geq 1$, $K_n/K_1$ is ramified and 
  		Fukuda's theorem complete the proof.
  	\end{proof}
  	
  	\medskip
  	
  	In the light of this result, we can start our construction to prove our main theorem.

  	\section{\bf The Proof of the Main Theorem }\label{sec4}	
  	
  	In the rest of this paper, let    $q_1\equiv  q_2\equiv q_3\equiv 3\pmod 8$   and $p\equiv 5\pmod 8$ be distinct prime numbers such that 
  	$\left( \frac{q_1q_2}{q_3} \right)=\left(\frac{q_3}{p}\right)=-1$ and  $\left( \frac{q_1}{p} \right)=\left( \frac{q_2}{p} \right)=1 $.

  	\begin{lemma}
  		Put $A(F)=\QQ(\sqrt{2q_1q_2},\sqrt{q_1q_3}, \sqrt{p} )$ and $C(F)=\QQ(\sqrt{2q_1q_2},\sqrt{pq_1q_3}, \sqrt{2p} )$, Then, the $2$-class group of $A(F)$ $($resp. $C(F)$$)$ is isomorphic to $\ZZ/2\ZZ\times\ZZ/2\ZZ$ $($resp. is cyclic$)$.
  	\end{lemma}	
  	\begin{proof}
  		Put $k_0=\QQ(\sqrt{p})$ and $k=\QQ(\sqrt{p}, \sqrt{2q_1q_2})=k_0(\sqrt{2q_1q_2})$, the class number of $k_0$ is odd. Since, we have $5$ primes (which are those above $2$, $q_1$ and $q_2$) that ramify in $k$, this implies by the ambiguous class number  formula that $\r2(\mathbf{C}l_2(k)=5-1-e=4-e$, where $e$ is defined by $(E_{k_0}: E_{k_0}\cap N_{k/k_0}(k) )=2^e$. As  $e \leq 2$, we have $\r2(\mathbf{C}l_2(k))\geq 2$. 
  		From the fact that $A(F)/k$ is a quadratic ramified extension, we deduce that $\r2(\mathbf{C}l_2(A(F)) \geq \r2(\mathbf{C}l_2(k)) $. Therefore $\r2(\mathbf{C}l_2(A(F)) \geq 2$.
  		Noting that	$A(F)/F$ is unramified quadratic extension and  the $2$-class group of $F$ is isomorphic to $\ZZ/2\ZZ\times\ZZ/2\ZZ$, we deduce, from  Remark \ref{rem2}, that $\mathbf{C}l_2(A(F))\simeq\ZZ/2\ZZ\times\ZZ/2\ZZ $.
  		As $K_1/F$ is unramified then $\mathbf{C}l_2(C(F))$ is cyclic.
  		
  	\end{proof}
  	
  	\begin{lemma}\label{m}
  		The $2$-class group of $\QQ(\sqrt{p},\sqrt{q_1q_2},\sqrt{q_1q_3})$ is isomorphic to $\ZZ/m\ZZ$, where $m=\frac{1}{2}h_2(pq_1q_2)$.
  	\end{lemma}
  	\begin{proof}
  		Put $S=\QQ(\sqrt{p},\sqrt{q_1q_2},\sqrt{q_1q_3})$ and  $L=\QQ(\sqrt{q_1q_3},\sqrt{pq_1q_2})$. Notice that   by the ambiguous class number formula applied to the extension $L/\QQ(\sqrt{q_1q_3})$, we get $\r2(Cl(L)=t-1-e$ where $e$ is defined by  $(E_{\QQ(\sqrt{q_1q_3})}: E_{\QQ(\sqrt{q_1q_3})}\cap N_{L/\QQ(\sqrt{q_1q_3})}(L) )=2^e$.
  		Depending on the value of  $\left(\frac{q_1q_3}{q_2}\right)=-1$ (or $1$), we have $\r2(\mathbf{C}l_2(L)=2-1-0=1$ (or $\r2(\mathbf{C}l_2(L)=3-1-1=1$ respectively). As a result $\mathbf{C}l_2(L)$ is a cyclic group. Since $S/L$ is a quadratic unramified extension, it follows, by class field theory,  that $\mathbf{C}l_2(S)$ is cyclic. Thus, we have $h_2(S)=\frac{1}{2}h_2(L)$. As according to \cite[Corollarry 18.4]{coner} and  \cite[Theorem 5]{ezra} and \cite[Lemma 3.3]{q}, we have $h_2(q_1q_3)=1 , h_2(pq_2q_3)=2$ and $q(L)=2$, then by class number formula, $h_2(L)=\frac{1}{4}q(L)h_2(q_1q_3)h_2(pq_1q_2)h_2(pq_2q_3)=\frac{1}{4}\cdot2\cdot1\cdot2\cdot h_2(pq_1q_2)=h_2(pq_1q_2)$. Hence $h_2(S)=\frac{1}{2}h_2(L)=\frac{1}{2}h_2(pq_1q_2)$.
  	\end{proof}
  	
  	
  	\begin{proposition}
  		For all $n\geq 1$, the $2$-class group of the field $$C_n(K)=\QQ(\sqrt{p}, \sqrt{q_1q_2}, \sqrt{q_1q_3},2\cos(2\pi/2^{n+2}))$$ is cyclic non trivial.
  	\end{proposition}
  	
  	\begin{proof}
  		By Lemma \ref{iso} the $2$-class group of $F$ is isomorphic to $\ZZ/2\ZZ\times\ZZ/2\ZZ$. $\QQ(\sqrt{p}, \sqrt{q_1q_2}, \sqrt{q_1q_3},\sqrt{2})=F(\sqrt{p},\sqrt{2})$ is an unramified abelian extension of $F$ of degree $4$, then this is the Hilbert 2-class field of $F$. So its $2$-class group is
  		cyclic $($cf. Figures \ref{fig1} and \ref{fig2}$)$. Using Fukuda’s theorem and Lemma \ref{m}, we get the result. 
  	\end{proof}
  	
  	Now we can prove our main theorem.
  	\begin{proof}[Proof of Theorem \ref{maintheorem}]
  		According to Lemma \ref{m}, the $2$-class group of $C(K)$ is cyclic of order $\frac{1}{2}h_2(pq_1q_2)$. If $h_2(pq_1q_2)=4$, then $h_2(C(K))=2$, and so, by Remark \ref{rem2} and Figure \ref{fig1}, the $2$-class groups of $A(K)$ and $B(K)$ are cyclic. Notice  furthermore that if  the $2$-class number of $C(F)=\QQ(\sqrt{2q_1q_2},\sqrt{pq_1q_3}, \sqrt{2p} )$ equals $4$, then 
  		the Hilbert $2$-class field tower of $K_1$ terminates at the first layer which is $K^{(1)}(\sqrt{2})$ $($cf. Figure \ref{fig1}$)$.
  		So the $2$-class number of $C_1(K)=\QQ(\sqrt{p}, \sqrt{q_1q_2}, \sqrt{q_1q_3},\sqrt{2})$ is equal to $2$. It follows
  		by Fukuda's theorem that for all $n\geq 1$, the $2$-class group of $C_n(K)=\QQ(\sqrt{p}, \sqrt{q_1q_2}, \sqrt{q_1q_3},2\cos(2\pi/2^{n+2}))$ is equal to $2$.
  		
  		Hence $\mathrm{Gal}(\mathcal{L}(K_n)/K_n)$ is abelian. The converse follows directly from Figures \ref{fig1} and \ref{fig2}.

  		Now assume that  $h_2(pq_1q_2)$ is divisible by $8$.  
  		We note that 
  		$\QQ_{2,n}\cap K=\QQ$, so by Lemma \ref{ineqcapker}, $|\ker(j_{A(K)/K})|\leq  |\ker(j_{A_n(K)/K_n})|.$
  		Since according to \cite[Theorem 1.1]{q}, the group
  		$\mathrm{Gal}(\mathcal{L}(K)/K)$ is dihedral, then  the results in Table \ref{tablecapi} imply that $|\ker(j_{A(K)/K})|=4$. Therefore, 
  		$	|\ker(j_{A_n(K)/K_n})|=4$ and so $\mathrm{Gal}(\mathcal{L}(K_n)/K_n)$ is dihedral (cf. Table \ref{tablecapi}).

  		In particular, if  $h_2(pq_1q_2)=8$ and   the $2$-class number of $C(F)$ equal $8$, then $2$-class numbers of $A(K)$ and $B(K)$ (resp. $A_1(K)$ and $B_1(K)$) are equal to $4$. It follows by Fukuda's theorem, that the $2$-class
  		number of $A_n(K)=A_1(K)(2\cos(2\pi/2^{n+1}))$ is equal to $4$.  Hence $\mathrm{Gal}(\mathcal{L}(K_n)/K_n)$ is   dihedral of order $8$. This completes the proof.
  	\end{proof}

  	\medskip

  	We close the paper with the   following numerical examples, that we could find using  by using   Pari/GP calculator software, of prime numbers that satisfy the conditions of the main theorem.
  	
  	\medskip

  	\begin{table}[H]
  		
  		{  {\centering\footnotesize \centering\renewcommand{\arraystretch}{1.6}
  				\setlength{\tabcolsep}{0.5cm}
  				$$\begin{tabular}{|c|c|c|c|c|c|c|c|c|c}
  					\hline
  					$p$ &$q_1$& $q_2$ & $q_3$  & $h_2(pq_1q_2)$ & $h_2(C(F))$ \\
  					\hline
  					13&	43& 179 & 3  &8 & 16 \\
  					\hline 
  					13	&	43& 419 & 3 &4 & 8 \\
  					\hline
  					13	&	211& 419 & 3 &16 & 32 \\
  					\hline
  				\end{tabular} $$ }}
  		
  		\caption{Some primes satisfying the main theorem conditions}	 
  	\end{table}
  	\medskip
  	We note that by using   Pari/GP calculator software, we   tested all primes $p$, $q_1$, $q_2$ and $q_3$  between $2$ and $500$.
  	None of these examples, satisfies	$h_2(pq_1q_2)=h_2(C(F))=4$ $($the case where $ \mathrm{Gal}(\mathcal{L}(K_n)/K_n)$ is abelian for all $n\geq 0)$ or  $h_2(pq_1q_2)=h_2(C(F))=8$  $($the case where $ \mathrm{Gal}(\mathcal{L}(K_n)/K_n)$ is isomorphic to  $D_8$, the dihedral group of order $8$, for all $n\geq 0$$)$.

  \end{document}